\documentclass[11pt]{article}
\usepackage[utf8]{inputenc}
\DeclareUnicodeCharacter{200B}{}   
\DeclareUnicodeCharacter{00A0}{~}  
\usepackage{amsmath,amssymb,amsthm}
\usepackage[margin=2.5cm]{geometry}
\usepackage{mathrsfs}
\usepackage{graphicx}
\usepackage{xcolor}

\newtheorem{theorem}{Theorem}[section]
\newtheorem{proposition}[theorem]{Proposition}
\newtheorem{lemma}[theorem]{Lemma}

\newtheorem{definition}[theorem]{Definition}
\newtheorem{remark}[theorem]{Remark}

\newcommand{\Ric}{\mathrm{Ric}}
\newcommand{\Hess}{\mathrm{Hess}}
\newcommand{\Vol}{\mathrm{Vol}}

\newcommand{\Per}{\mathrm{Per}}

\title{\large\bf On the L\'evy--Gromov isoperimetric inequality and concentration of measure on $K$-super Perelman Ricci flows}
\author{\ \ Xiang-Dong Li
\thanks{Research of X.-D. Li has been supported by National Key R$\&$D Program of China (No. 2020YF0712700) and NSFC No. 12171458.}}

\begin{document}
\maketitle

\begin{abstract}
In this paper, we prove the equivalence between the \(K\)-super Perelman Ricci flow property and the Bakry--Ledoux functional form of the extended L\'evy--Gromov isoperimetric inequality on time-dependent Riemannian manifolds.
This extends the famous result of Bakry and Ledoux on the L\'evy--Gromov isoperimetric inequality from static Riemannian manifolds with $\Gamma_{2}\geq K\Gamma$ to time-dependent manifolds with the dynamic \(K\)-super Perelman Ricci flow property.
As an application, we obtain Gaussian isoperimetry and concentration in the initial metric under a fixed probability measure and an explicit convergence-to-equilibrium assumption.
We also discuss stationary one-dimensional models and the limits of frozen-time comparison.
The proofs are based on the dynamic Bakry--\'Emery--Ledoux semigroup approach, the time-dependent Kato inequality, and the dynamic Bochner formula for the time-dependent Witten Laplacian.
\end{abstract}

\vskip 2mm


\tableofcontents

\section{Introduction}

The L\'evy–Gromov isoperimetric inequality states 
that if $M$ is an $n$-dimensional ($n\geq2$) compact connected Riemannian manifold with Ricci curvature bounded below by $Rg$ with $R>0$, then its isoperimetric profile 
is no less than the isoperimetric profile of the sphere of dimension
$n$ and constant sectional curvature $R/(n-1)$. In other words, if we denote by $\sigma(r)$ the normalized
volume of a geodesic ball of radius $r>0$ on the $n$-dimensional sphere with sectional curvature $R/(n-1)$,
for every subset $A$ in $M$ with smooth boundary $\partial A$, one has
\begin{eqnarray}
\sigma'\circ \sigma^{-1}(\mu(A))\leq \mu_+(\partial A), \label{LGI1}
\end{eqnarray}
where $\mu$ denotes the normalized Riemannian 
measure on $M$ and $\mu_+$ denotes
the Minkowski content (i.e, the surface measure) of the boundary $\partial A$ of $A$, which is defined by
\begin{eqnarray}
\mu_+(\partial A) =\lim\inf\limits_{r\rightarrow 0} {\mu(A_r)-\mu(A)\over r},
\end{eqnarray}
where $A_r=\{x\in M:d(x,A)\leq r\}$ for the geodesic distance $d$. On the spherical model, geodesic balls attain equality. For nonsmooth sets, outer Minkowski content is distinguished from weighted BV perimeter.

In \cite{BL1996}, Bakry and Ledoux extended the L\'evy-Gromov  isoperimetric inequality to a form of functional inequality for a class of symmetric diffusion operators on complete Riemannian manifolds satisfying the so-called CD$(R, \infty)$-condition. In particular, it holds for the finite and infinite dimensional Ornstein-Uhlenbeck operators on the Gaussian space $(\mathbb{R}^n, \gamma_n)$ and the infinite dimensional Wiener space $(W, \mu)$, where $\gamma_n$ is the standard $N(0, 1)$-Gaussian measure on $(\mathbb{R}^n, \mathcal{B}(\mathbb{R}^n))$, and $\mu$ is the standard Wiener measure on the Wiener path space of continuous paths starting at zero (on $[0,T]$ for finite $T$, or $[0,\infty)$). 

The Gaussian isoperimetric inequality itself was proved by Borell and
Sudakov--Tsirelson \cite{Borell1975,SudakovTsirelson1974}.
Its functional formulations were developed by Bobkov
\cite{Bobkov1996,Bobkov1997}; the curvature-based semigroup comparison
used here is due to Bakry--Ledoux \cite{BL1996}. Thus the Gaussian
profile, its functional form, and its stationary semigroup treatment
are established ingredients.

\begin{theorem} [Bakry-Ledoux \cite{BL1996}]\label{Th-BLLG}Let $L$ be a Markov diffusion operator with invariant probability measure $\mu$ and with curvature $R>0$. Then, for every $f$ in $\mathcal{A}=C_b^\infty(M, [0, 1])$,
\begin{eqnarray}
\sqrt{R}\mathcal{U}(\mu(f))\leq \int_M\sqrt{ R\mathcal{U}^2(f)+\Gamma(f)}d\mu, \label{GLI2}
\end{eqnarray}
and
\begin{eqnarray}
\sqrt{R}\left[\mathcal{U}(\mu(f))-\int_M\mathcal{U}(f)d\mu\right]\leq \int_M\sqrt{\Gamma(f)}d\mu. \label{GLI3}
\end{eqnarray}
where $\mu(f)=\int_M fd\mu$, $\Gamma(f)=|\nabla f|^2$. 
\end{theorem}

Here $\mathcal{U}=\Phi' \circ \Phi^{-1}$ is the isoperimetric profile function defined by the Gaussian cumulative distribution function $\Phi(r)={1\over \sqrt{2\pi}}\int_{-\infty}^r e^{-{x^2\over 2}}dx$ on $\mathbb{R}$, and the meaning of the curvature of a Markov diffusion operator is defined by the standard way in the $\Gamma_2$-theory \cite{BE1984, BL1996}.  
See Definition \ref{Gamma2} in Section 2 below. 

For smooth sets, approximate $1_A$ by smooth functions in $[0,1]$ whose gradient integrals converge to weighted perimeter. Since $\mathcal U(0)=\mathcal U(1)=0$, inequality \eqref{GLI3} passes to the perimeter bound. For Borel sets use distance cutoffs realizing the lower Minkowski content, followed by smooth approximation; pointwise convergence alone does not control the gradient term. This gives
\begin{eqnarray}
\sqrt{R}\mathcal{U}(\mu(A))\leq \mu_+(\partial A). \label{GLI4}
\end{eqnarray}
In particular, when $R=1$, it reads 
\begin{eqnarray}
\mathcal{U}(\mu(A))\leq \mu_+(\partial A). \label{GLI5}
\end{eqnarray}
Hence, the isoperimetric profile function of $\mu$ is 
larger than or equal to the Gaussian
isoperimetric function $\mathcal{U}$,
 which is the analogue of L\'evy–Gromov’s isoperimetric inequality.

For $R=1$, this differential inequality may also be integrated to yield that whenever A
is a Borel set in $(M, d)$ with $\mu(A)\geq \Phi(a)\geq \Phi(0)={1\over 2}$ for some real number $a$, then for every
$r\geq 0$, it holds
\begin{eqnarray}
\mu(A_r) \geq \Phi(a+r). 
\end{eqnarray}
For example, if $f$ is such that $\Gamma(f)\leq 1$ and if $\mu(\{f\leq m\})
\geq {1\over 2}$, then for every $r\geq 0$, we have
\begin{eqnarray}
\mu(\{f\leq m+r\}) \geq \Phi(r)\geq 1-{1\over 2}e^{-r^2/2}. 
\end{eqnarray}
As pointed out by Bakry and Ledoux \cite{BL1996}, this property may also be seen as an infinite dimensional analogue of the
Riemannian comparison theorems of volumes of balls (cf. \cite{Grm4}).

To better explain the motivation of our work, let us mention that in our previous paper with Songzi Li \cite{LL20},  we introduced the notion of $K$-super Perelman Ricci flow and proved the equivalence between the $K$-super Ricci flow and a family of Log-Sobolev 
inequalities and Poincar\'e inequalities for the heat semigroup generated by  
time-dependent Witten Laplacian.  More precisely, we proved the following 

\begin{theorem}[Theorem 1.1 in \cite{LL20}]\label{Th-LSI}   Let $K\in \mathbb{R}$, $T>0$, $M$ be a manifold equipped with a family of time-dependent
complete Riemannian metrics and $C^2$-potentials $(g(t), \phi(t), t \in [0, T ])$. 
Let $L_t =\Delta_{g(t)}-\nabla_{g(t)}\phi(t) \cdot \nabla_{g(t)}$ be the time-dependent Witten Laplacian on $(M, g(t), \phi(t))$, $P_{s,t}$ be the time inhomogeneous heat semigroup generated by $L_t$, i.e., $u(s, t, x) =
P_{s,t} f (x)$ is the solution to the heat equation $\partial_t u = L_tu$ with the initial condition $u(s,s,\cdot) = f$ , where $0 \leq s < t \leq T$, and initially $f$ is smooth, bounded away from zero, and has bounded derivatives. Under the regularity hypotheses for the heat evolution stated below, the following statements are equivalent; further data follow by approximation when all terms are defined:

(i) $(M, g(t), \phi(t), t \in [0, T ])$ is a K-super Perelman Ricci flow in the sense that
\begin{eqnarray*}
{1\over 2}{\partial g\over \partial t}+Ric(L)\geq Kg. 
\end{eqnarray*}

(ii) for $0 \leq s < t \leq T$, the following logarithmic Sobolev inequality holds
\begin{eqnarray}
P_{s, t}(f\log f)-P_{s, t}f\log P_{s, t}f\leq {{1-e^{-2K(t-s)}\over 2K}}P_{s, t}\left({|\nabla f|^2\over f}\right), \ \ \ \ \forall t\in [0, T],\label{LSI}
\end{eqnarray}

(iii) for $0 \leq s < t \leq T$, the following reversal logarithmic Sobolev inequality holds
\begin{eqnarray}
{|\nabla P_{s, t}f|^2\over P_{s, t} f}\leq {{2K\over e^{2K(t-s)}-1}}\left(P_{s, t}(f\log
f)-P_{s, t}f\log P_{s, t}f\right), \ \ \ \ \forall t\in [0, T].\label{RLSI}
\end{eqnarray}

(iv) for all $0 \leq s < t \leq T$, the following Poincaré inequality holds
\begin{eqnarray*}
P_{s,t} f^2 -(P_{s,t} f)^2 \leq {1-e^{-2K(t-s)}\over K}P_{s,t} |\nabla f|^2,
\end{eqnarray*}

(v) for all $0 \leq s < t \leq T$, the following reversal Poincaré inequality holds
\begin{eqnarray*}
|\nabla P_{s,t} f |^2\leq  {K\over e^{2K(t-s)} -1}(P_{s,t} f^2 - (P_{s,t}f)^2). 
\end{eqnarray*}

(vi) for all $0 \leq s < t \leq T$, the following gradient estimate holds
\begin{eqnarray*}
|\nabla P_{s,t}f |^2 \leq e^{-2K(t-s)}P_{s,t} (|\nabla f |^2).
\end{eqnarray*}
\end{theorem}
The gradients of initial data in these inequalities are evaluated in
$g(s)$, while gradients of $P_{s,t}f$ are evaluated in $g(t)$.
At $K=0$ the logarithmic Sobolev coefficients are $t-s$ and
$(t-s)^{-1}$, the forward Poincare coefficient is $2(t-s)$, and
the reverse Poincare coefficient is $[2(t-s)]^{-1}$.

After stating the above theorem on pp. 3155--3156, we wrote the following in Remark 1.2 on p. 3156 of \cite{LL20}. The bracketed reference numbers inside the quotation belong to that paper:

{\it 
``Theorem 1.1 can be viewed as a generalization of the well-known result
due to Bakry and Ledoux [3] for the equivalence between the CD$(K,\infty)$-condition,
the logarithmic Sobolev inequalities, the Poincar\'e inequalities, and the gradient estimate (21) for the heat semigroup generated by the time-independent Witten Laplacian on complete Riemannian manifolds. The proof of Theorem 1.1 is inspired by the semigroup argument due to Bakry and Ledoux [3].  Indeed, using a similar approach
as in the proof of Theorem 1.1, we can further prove the equivalence between the
Bakry–Ledoux–Gromov–L\'evy isoperimetric inequality (see [2]) and the $(K,\infty)$-
super Perelman Ricci flows (16). To save the length of the paper, we will do this
in a forthcoming paper} ...... ''

Indeed, the first version of \cite{LL20} is posted on arxiv on December 22, 2014, see \cite{LiLi2014arxiv}. In Remark 2.1 on p. 12 of \cite{LiLi2014arxiv}, we wrote the following sentences:

``{\it Similarly to the above proof of the Log-Sobolev inequalities, we can also prove
the Poincar\'e inequality, the reversal Poincar\'e inequality as well as the L\'evy-Gromov isoperimetric inequality on complete Riemannian manifolds equipped with $K$-super Perelman Ricci
flow. To save the length of the paper, we will do these in a forthcoming paper}.''

The purpose of this paper is to prove the equivalence between the $K$-super Perelman Ricci flow property and the Bakry-Ledoux's functional inequality version of the extended L\'evy-Gromov  isoperimetric inequality on complete Riemannian manifolds with time-dependent Riemannian metrics and potentials.  In particular, the extended L\'evy-Gromov  isoperimetric inequality holds for the symmetric diffusion operators  on the $K$-Perelman Ricci flow (see Theorem \ref{Th-GL} below), which can be regarded as the natural extension of the  finite and infinite dimensional Ornstein-Uhlenbeck operators on the Gaussian space $(\mathbb{R}^n, \gamma_n)$ and the infinite dimensional Wiener space $(W, \mu)$. Under a fixed probability measure and an explicit mixing assumption, we deduce concentration in the initial metric. The one-dimensional examples separate stationary comparison from dynamic interpolation.

\paragraph{Related work and scope.}
The use of functional inequalities to characterize evolving curvature
has several predecessors. McCann--Topping \cite{McCannTopping2010} characterized smooth
super Ricci flows by transport properties. Sturm \cite{Sturm2018} and
Kopfer--Sturm \cite{KopferSturm2018} developed the corresponding theory
on time-dependent metric measure spaces, relating entropy convexity,
heat-flow gradient estimates, and dynamic Bochner inequalities.
Kopfer--Sturm \cite{KopferSturm2021} also established local Poincare,
logarithmic Sobolev and Harnack characterizations. These results already
provide the general characterization framework. Theorem~\ref{Th-LSI}
is recalled from \cite{LL20} which was proved in our 2014 preprint \cite{LiLi2014arxiv}, not claimed as a result of this paper.

There is also direct overlap in the Ricci-flow case. Koirala's preprint
\cite{Koirala2026} proves sharp Gaussian isoperimetry for conjugate
heat-kernel measures on closed Ricci flows. The exact overlap with Theorem~\ref{Th-GL} is explained below. Hein--Naber
\cite{HeinNaber2014} had previously proved sharp logarithmic Sobolev
inequalities and Gaussian concentration for these measures, while
Bamler \cite[Theorem 4.1]{Bamler2020} obtained a sharp gradient estimate
in Gaussian distribution coordinates on super Ricci flows\footnote{We would like to point out that this paragraph is offered by AI just before the paper was submit for posting.}.

The focus here is an explicit interpolation involving the Gaussian
profile and the time-dependent Witten Laplacian, with coefficient
$C_{\alpha,K}$,
and its converse for a single fixed $\alpha>0$ after every initial
time. Its stationary parameter family and perturbative converse are
already in \cite{BL1996}. Also, constant nonzero $K$ can be handled
by space--time rescaling in the general super Ricci flow framework
\cite[Theorem 1.11]{KopferSturm2018}. The comparisons in
Section~\ref{sec:one-dim} are included as background and examples.
Accordingly, the weighted dynamic formulation below is distinguished
from the established characterization framework, the stationary
parameter family, and the overlapping Ricci-flow special case.

The earlier version of Sections 1-3 was written in 2015, and Section 4 was completed in 2024. However, for many reasons we have not submitted the paper to any journal or posted it in any place. In April and May 2024, the author reported the main results of Sections 1-4 in seminar talks at Wuhan University, Sichuan University and University of Science and Technology of China. Section 5 is written and then the whole paper is completed very recently under the help of AI. 

\medskip
\noindent{\bf Acknowledgment}.  The author would like to express his gratitude to Prof. Dominique Bakry, Dr. Songzi Li and Dr. Yuzhao Wang for helpful discussions during the past years.  The author would like to thank Professors Zechun Hu, Wei Liu, Kening Lv, Bing Wang and Liming Wu for their interests and invitations to give seminar talks in Wuhan, Chengdu and Hefei in 2024. 

\section{L\'evy-Gromov isoperimetric inequality on super Perelman Ricci flows}

Let $(M, g(t), t\in [0, T])$ be a complete Riemannian manifold equipped with a family of time dependent metrics,  $(\phi(t), t\in [0, T])$ be a family of $C^2$-potential functions.  Let 
$d\mu=e^{-\phi(t)}dv_{g(t)}$, and denote 
$$L:=L_t=L_{g(t), \phi(t)}:=\Delta_{g(t)}-\nabla_{g(t)}\phi(t)\cdot\nabla_{g(t)}
$$
be the time dependent Witten Laplacian on $(M, g(t), \phi(t))$.

\begin{definition} \label{Gamma2} Define the time-dependent carre du champ and its iteration by\begin{eqnarray*}
2\Gamma_{t}(f, g)&=&L_{t}(fg)-fL_{t}g-gL_tf,\\
2\Gamma_{2, t}(f, g)&=&L_{t}\Gamma_{t}(f, g)-\Gamma_{t}(f, L_{t}g)-\Gamma_{t}(L_{t}f, g).
\end{eqnarray*}
Here $f, g\in \mathcal{A}=C_b^\infty(M)$. We denote $\Gamma_t(f)=\Gamma_t(f,f)$, and $\Gamma_{2,t}(f)=\Gamma_{2,t}(f,f)$. 
In the case where $(M, g, \phi, L)$ is time-independent, we use the notation $\Gamma$ and $\Gamma_2$. 

Let $m\in [n, \infty)$ and $K\in \mathbb{R}$ be constants. Following \cite{BE1984, BL1996}, we say that the CD$(K, m)$ condition holds for $L$ if 
$$
\Gamma_{2}(f)\geq {|Lf|^2\over m}+K\Gamma(f), \ \ \ \forall~ f\in   \mathcal{A}=C_b^\infty(M),$$
and we say that the CD$(K, \infty)$ condition holds for $L$ if 
$$
\Gamma_{2}(f)\geq K\Gamma(f), \ \ \ \forall~ f\in   \mathcal{A}=C_b^\infty(M),$$
In this case, we call $K$ a lower bound of the Bakry-Emery Ricci curvature of $L$ (see Theorem \ref{Th-BLLG}).  
\end{definition}

For $0\leq s\leq t\leq T$, let $P_{s, t}f(\cdot)=u(s, t, \cdot)$ be the positive solution to the heat equation 
\begin{eqnarray*}
\partial_t u(s, t)&=&L_{t}u(s, t), \ \ \ \ \forall\  t\in [s, T],\\
u(s, s)&=&f. 
\end{eqnarray*}
When $s=0$, set $P_t=P_{0, t}$ for all $t>0$.

For the analytic arguments in Sections 2--4, we assume that $M$ is connected and without boundary, that $g(t)$ and $\phi(t)$ are smooth, and that on every compact time interval the metrics are uniformly equivalent to $g(0)$, have uniformly positive injectivity radius and uniformly bounded Riemannian curvature and its covariant derivatives, and that $\partial_t g$, $\nabla\phi$ and their spatial derivatives through order two are uniformly bounded. The evolution $P_{s,t}$ is the conservative positive heat evolution. These are sufficient hypotheses for the differentiations, gradient bounds, exhaustion and dominated convergence used below. 
Gaussian Ornstein--Uhlenbeck models, whose drift is unbounded but explicit, are treated directly in Section~\ref{sec:one-dim}.

Let 
\begin{eqnarray*}
Ric(L_t)=Ric_{g(t)}+\nabla^2_{g(t)}\ \phi(t)
\end{eqnarray*}
be the Bakry-Emery Ricci curvature of the time-dependent Witten Laplacian $L_t$ on $(M, g(t), \phi(t))$. In our previous work \cite{LL20} with S. Li, we introduce the following 

\begin{definition} We call $(M, g(t), \phi(t), t\in [0, T])$ a  $K$-super Perelman Ricci flow\footnote{The terminology is inherited from Perelman's $\mathcal{W}$-entropy, where the case $K=0$ corresponds to the modified Ricci flow. The case $K\neq0$ is the natural Bakry--\'Emery analogue: in the stationary case it reduces to $CD(K,\infty)$, while in the evolving case the metric derivative must be retained, and the stationary one dimensional examples in Section~\ref{sec:one-dim} have Bakry--\'Emery curvature $K$. For $K<0$, a truncated density proportional to $e^{|K|x^2/2}$ is not a hyperbolic space form or a universal extremal model.}, if $(g(t), \phi(t), t\in [0, T])$ satisfies the following inequality 
\begin{eqnarray}
{1\over 2}{\partial g\over \partial t}+Ric(L_t)\geq Kg, \label{KsuperPRF}
\end{eqnarray}
where $K\in \mathbb{R}$ is a constant independent of  $t\in [0, T]$.
\end{definition}

Now we are in a position to state the main result of this paper. 

\begin{theorem}\label{Th-GL} Let $(M, g(t), \phi(t), t\in [0, T])$ be a complete $K$-super Perelman 
Ricci flow for some $K\in\mathbb R$. Then, for every smooth $0\leq f\leq 1$ with bounded derivatives, $\alpha\geq 0$ and $0\leq s\leq t\leq T$, let
\begin{eqnarray}
G(s, t)=P_{s, t}\left(
\sqrt{\mathcal{U}^2(P_s f)+C_{\alpha, K}(t-s) |\nabla P_s f|^2}\right),
\end{eqnarray}
where $\mathcal{U}=\Phi' \circ \Phi^{-1}$, $\Phi(r)=(2\pi)^{-1/2}\int_{-\infty}^r e^{-x^2/2}dx$, $r\in \mathbb{R}$, and 
\[
C_{\alpha,K}(t)=\begin{cases}
(1-e^{-2Kt})/K+\alpha e^{-2Kt},&K\ne0,\\
2t+\alpha,&K=0,
\end{cases}\qquad t\in[0,T].
\]
For fixed $t$, the map $s\mapsto G(s,t)$ is non-increasing on
$[0,t]$. For data bounded away from $0,1$ and $0<s<t$, its derivative
satisfies 
\begin{eqnarray*}
{d\over ds} G(s, t)\leq 0.
\end{eqnarray*}
Thus
\begin{eqnarray*}
G(t, t)\leq G(s, t)\leq G(0, t).
\end{eqnarray*}
Equivalently, let 
\[
A_t(z)=\sqrt{\mathcal U^2(z)+\alpha|\nabla_{g(t)}z|^2_{g(t)}},
\qquad
B_t(f)=\sqrt{\mathcal U^2(f)+C_{\alpha,K}(t)|\nabla_{g(0)}f|^2_{g(0)}},
\] then
\begin{eqnarray}
A_t(P_tf)\leq P_{s, t}\left(
\sqrt{\mathcal{U}^2(P_s f)+C_{\alpha, K}(t-s) |\nabla_{g(s)} P_s f|^2}\right)\leq P_{t}\left(B_t(f)\right). \label{ISO-3}
\end{eqnarray}
The same interpolation holds after every initial time $r$, with
$P_s f,P_t f$ replaced by $P_{r,s}f,P_{r,t}f$ and initial gradients
evaluated in $g(r)$. Conversely, it is enough that for one fixed
$\alpha>0$, every admissible $f$, and every $0\leq r\leq t\leq T$,
\begin{equation}\label{ISO-restarted}
\sqrt{\mathcal U^2(P_{r,t}f)+\alpha|\nabla_{g(t)}P_{r,t}f|^2}
\leq P_{r,t}\!\left(
\sqrt{\mathcal U^2(f)+C_{\alpha,K}(t-r)|\nabla_{g(r)}f|^2}\right).
\end{equation}
Then \eqref{KsuperPRF} holds on $[0,T]$.
\end{theorem}

\begin{remark}[Exact overlap with known special cases]
\label{rem:literature-overlap}
For a stationary generator, the endpoint inequality of
Theorem~\ref{Th-GL}, for all $\alpha\geq0$ and $K\in\mathbb R$,
is exactly \cite[Theorem 2.1]{BL1996}. The fixed-$\alpha$ converse
by small perturbation is also given there, on p.~271.
For a closed Ricci flow with $\phi=0$, $K=0$ and $\alpha=0$,
\eqref{ISO-restarted} becomes
\[
\mathcal U(P_{s,t}f)(x)\leq
P_{s,t}\!\left(\sqrt{\mathcal U^2(f)+2(t-s)|\nabla_{g(s)}f|^2}\right)(x).
\]
The probability measure representing $f\mapsto P_{s,t}f(x)$ is the
conjugate heat-kernel measure at time $s$ based at $(x,t)$.
Thus this is exactly the functional inequality in
\cite[Theorem 2.1]{Koirala2026}; its perimeter consequence is
\cite[Theorem 1.1]{Koirala2026}. This special case requires neither
a fixed ambient probability measure nor an infinite-time mixing
assumption. The present formulation additionally treats a general
time-dependent gradient drift, $K$, the full $\alpha$ interpolation,
and the time-restarted converse; the overlap should be explicit\footnote{We would like to point out that this remark is offered by AI just before the paper was submit for posting.}.
\end{remark}

For a connected stationary diffusion with $\Ric(L)\geq Kg$,
$K>0$, and invariant probability measure $\mu$, the interpolation
recovers the Bakry--Ledoux inequality. Indeed, invariance of $\mu$
and $G(t,t)\leq G(s,t)\leq G(0,t)$ give an integrated comparison.
As $t\to\infty$, $C_{\alpha,K}(t-s)\to K^{-1}$,
$P_tf\to\mu(f)$ in $L^1(\mu)$, and the gradient estimate gives
$|\nabla P_tf|\to0$ for smooth bounded data with bounded gradient.
Taking the limit, using boundedness of $\mathcal U$ and dominated
convergence, yields for each fixed $s\geq0$
\[
\sqrt K\mathcal U(\mu(f))\leq
\int_M\sqrt{K\mathcal U^2(P_sf)+|\nabla P_sf|^2}\,d\mu
\leq\int_M\sqrt{K\mathcal U^2(f)+|\nabla f|^2}\,d\mu.
\]
This is \eqref{GLI2}. The stationary Gaussian model is covered directly
by \cite{BL1996}; it does not require the bounded-drift hypothesis.

Theorem \ref{Th-GL} will be proved in Section 3. As its application, we will prove the measure concentration inequality on time-dependent Riemannian manifolds. See Section~\ref{sec:concentration} below.

\begin{remark} 
Recall that the Gaussian isoperimetric profile function $\mathcal{U}=\Phi' \circ \Phi^{-1}$ defined on $[0, 1]$ is non-negative, concave, symmetric with respect
to the vertical line $x={1\over 2}$ 
with a maximum there equal to $(2\pi)^{-1/2}$ 
and such that $\mathcal{U}(0) = \mathcal{U}(1)= 0$. Its behavior at $0$, or at $1$ 
 by symmetry, is given by the equivalence
\begin{eqnarray*}
 \mathcal{U}(x)\approx x\sqrt{2\log 1/x} \ \ {\rm as}\ \  x\rightarrow 0.
 \end{eqnarray*}
Moreover, it is worth to recall that  $\mathcal{U}$ satisfies the differential
 equation
\begin{eqnarray} 
 \mathcal{U} \mathcal{U}''=-1.  \label{UODE}
 \end{eqnarray}

On p. 271 of \cite{BL1996},  Bakry and  Ledoux pointed out that, if one replaces the Gaussian isoperimetric profile function by a function $\mathcal{U}$ satisfying
$$\mathcal{U} \mathcal{U}''=1,$$
the  proof and statements of Theorem \ref{Th-BLLG} may also be given with a function $\mathcal{U}$ satisfying  $\mathcal{U} \mathcal{U}''=1$. This would correspond to an isoperimetric model with density $e^{x^2/2}$. This density $e^{x^2/2}$ has infinite mass on the full line, and truncation changes the support and normalization. No universal negative-curvature
probability comparison follows from this formal substitution.
\end{remark}

\begin{remark} Note that in the proof of Theorem \ref{Th-GL}, the function $C$ satisfies the  condition \eqref{InequalityofC}, that is 
$$\tfrac12C_{\alpha, K}'+KC_{\alpha, K}\geq-\mathcal U\mathcal U''.$$
Similarly to the stationary case as studied in \cite{BL1996}, we can extend the proof and the statements of Theorem \ref{Th-GL} to the isoperimetric profile function  $\mathcal{U}$ satisfying  $\mathcal{U} \mathcal{U}''=1$. 
 To save the length of the paper, we omit it. 
\end{remark}

\section{Proof of Theorem \ref{Th-GL}}

\subsection{Some calculations and time-dependent Kato inequality}

 To prove the L\'evy-Gromov isoperimetric inequality in Theorem \ref{Th-GL}, let us first recall

\begin{lemma}[\cite{LiLi2014arxiv, LiLi2015PJM, LiLi2018JFA, LL20}]\label{lem:energy-derivative}
Let $(M,g(t))_{t\in[0,T]}$ be a smooth family of complete Riemannian metrics, and let $u(\cdot,t)$ be a smooth family of functions. Then, pointwise on $M$,
\begin{equation}\label{eq:energy-derivative}
\frac{\partial}{\partial t}\bigl|\nabla u(t)\bigr|^2_{g(t)}
=-\bigl(\partial_t g(t)\bigr)\bigl(\nabla^{g(t)}u(t),\nabla^{g(t)}u(t)\bigr)
+2\bigl\langle \nabla^{g(t)}\partial_t u(t),\,\nabla^{g(t)}u(t)\bigr\rangle_{g(t)}.
\end{equation}
\end{lemma}

\begin{proof} For the convenience of the reader, we give a proof of the lemma. 
Fix $p\in M$ and a local chart $(x^1,\dots,x^n)$ near $p$. Write $u_i=\partial_i u$, $g_{ij}=g(\partial_i,\partial_j)$ and $g^{ij}$ for the inverse matrix, so that
\[
\bigl|\nabla u\bigr|^2_g=g^{ij}u_i u_j .
\]
Differentiating in $t$ gives
\[
\frac{\partial}{\partial t}\bigl(g^{ij}u_iu_j\bigr)
=\bigl(\partial_t g^{ij}\bigr)u_iu_j
+2g^{ij}(\partial_t u_i)u_j .
\]
The first term is the derivative of the inverse metric. Since $g^{ik}g_{kj}=\delta^i_j$, differentiating and multiplying by $g^{lj}$ yields
\[
\partial_t g^{ij}
=-g^{ik}\bigl(\partial_t g_{kl}\bigr)g^{lj}.
\]
Substituting,
\[
\bigl(\partial_t g^{ij}\bigr)u_iu_j
=-g^{ik}\bigl(\partial_t g_{kl}\bigr)g^{lj}u_iu_j
=-\bigl(\partial_t g\bigr)\bigl(\nabla u,\nabla u\bigr),
\]
because $g^{ik}u_i$ and $g^{lj}u_j$ are the components of $\nabla u$. The second term is
\[
2g^{ij}(\partial_t u_i)u_j
=2\bigl\langle \nabla\partial_t u,\,\nabla u\bigr\rangle_g .
\]
Adding the two pieces gives \eqref{eq:energy-derivative}. Since both sides are invariant under changes of coordinates, the identity holds globally.
\end{proof}

\begin{remark}\label{rem:energy-derivative}
We emphasize two different time conventions.
\begin{itemize}
\item Applying \eqref{eq:energy-derivative}  in Lemma \ref{lem:energy-derivative} to the backward heat equation
 $\partial_t u=-L u$ and using the Bochner identity
\[
L|\nabla u|^2=2|\nabla^2u|^2+2\Ric(L)(\nabla u,\nabla u)+2\langle\nabla u,\nabla Lu\rangle ,
\]
the term $2\langle\nabla\partial_t u,\nabla u\rangle$ exactly cancels the last term of the Bochner identity. In this case, we have 
\[
(\partial_t+L)|\nabla u|^2
=2|\nabla^2u|^2+2\Bigl(\Ric(L)-\tfrac12\partial_t g\Bigr)(\nabla u,\nabla u).
\]
\item Applying \eqref{eq:energy-derivative} in Lemma \ref{lem:energy-derivative}to the backward-time family $u=P_{T-s}f$ with $g=g(T-s)$, one has 
$\partial_s g(T-s)=-(\partial_t g)|_{T-s}$
and $\partial_s u=-L u$. Thus the term $-\partial_s g(\nabla u,\nabla u)$ becomes $+(\partial_t g)|_{T-s}(\nabla u,\nabla u)$, and after combining with the Bochner identity one obtains
\[
(L_{T-s}+\partial_s)|\nabla u|^2
=2|\nabla^2u|^2
+2\Bigl(\Ric(L_{T-s})+\tfrac12(\partial_t g)\big|_{T-s}\Bigr)(\nabla u,\nabla u).
\]
This is also the identity used in the logarithmic Sobolev argument in our previous work with S. Li in \cite{LiLi2014arxiv, LL20}, with the coefficient $\tfrac12\partial_t g+\Ric(L)$ evaluated at $T-s$ and matching the $K$-super Perelman condition $\tfrac12\partial_t g+\Ric(L)\ge Kg$.
\end{itemize}
\end{remark}

\begin{proposition} \label{PhiK}
Let $\Psi$ be smooth on $\mathbb{R}^3$, $f\in \mathcal{A}=C_b^\infty(M, [0, 1])$. Then, for all $s\in (0, T]$, it holds
\begin{eqnarray*}
{\partial\over \partial s}P_{T-s, T}\left(\Psi(s, P_{T-s}f, \Gamma(P_{T-s}f))\right)=P_{T-s, T}(J),
\end{eqnarray*}
with
\begin{eqnarray*}
J&=&\partial_1 \Psi+2\partial_3\Psi \Gamma_{2}(v)+\partial_3\Psi(\partial_tg)|_{T-s}(\nabla v,\nabla v)\\
& &+\partial_2^2\Psi \Gamma_{T-s}(v)+2\partial_2\partial_3\Psi \Gamma(v, \Gamma(v))+\partial_3^2\Psi\Gamma(\Gamma(v)),
\end{eqnarray*}
where $\partial_1 ={\partial \over \partial s}$, $\partial_2 ={\partial \over \partial x}$, $\partial_3 ={\partial \over \partial y}$, $\Gamma=\Gamma_{T-s}$, $\Gamma_2=\Gamma_{2, T-s}$, $v=P_{T-s}f$, and 
$$\Psi=\Psi(s, P_{T-s}f, \Gamma(P_{T-s}f)), s\in [0, T].$$
\end{proposition}
{\it Proof}. Note that $\partial_s P_{s,t} f = -P_{s,t} L_{s} f$, and $\partial_t P_{s,t} f = L_t P_{s,t} f$. By the chain rule, we have
\begin{eqnarray*}
{\partial\over \partial s}P_{T-s, T}\left(\Psi(s, P_{T-s}f, \Gamma(P_{T-s}f))\right)\\
=P_{T-s, T}\left(L_{T-s}+{\partial\over \partial s}\right)\left(\Psi(s, P_{T-s}f, \Gamma(P_{T-s}f))\right).
\end{eqnarray*}
By the diffusion property of the time-inhomogeneous Markov semigroup, we have
\begin{eqnarray*}
& &\left(L_{T-s}+{\partial\over \partial s}\right)\Psi(s, P_{T-s}f, \Gamma(P_{T-s}f))\\
&=&\partial_2\Psi L_{T-s}P_{T-s}f+\partial_3 \Psi L_{T-s}\Gamma(P_{T-s}f)+\partial_2^2\Psi \Gamma(P_{T-s}f)\\
& &\hskip0.5cm +2\partial_2\partial_3\Psi\Gamma(P_{T-s}f, \Gamma(P_{T-s}f))+\partial_3^2\Psi\Gamma(\Gamma(P_{T-s}f))\\
& &\hskip0.5cm +\partial_1 \Psi+\partial_2\Psi \partial_sP_{T-s}f+\partial_3\Psi \partial_s\Gamma(P_{T-s}f).
\end{eqnarray*}
Now compute the $s$-derivative of the energy density $\Gamma(P_{T-s}f)=|\nabla P_{T-s}f|^2_{g(T-s)}$. By the chain rule for the inverse metric, and using $\partial_s(g(T-s))=-\left.(\partial_t g)\right|_{t=T-s}$,
\begin{eqnarray*}
\partial_s \Gamma(P_{T-s}f)&=&{\partial\over \partial s}|\nabla P_{T-s}f|^2_{g(T-s)}\\
&=&-2\langle \nabla P_{T-s}f, \nabla L_{T-s}P_{T-s}f\rangle+\left.(\partial_t g)\right|_{T-s}(\nabla P_{T-s}f, \nabla P_{T-s}f)\\
&=&-2\Gamma(P_{T-s}f, L_{T-s}P_{T-s}f)+\left.(\partial_t g)\right|_{T-s}(\nabla P_{T-s}f, \nabla P_{T-s}f).
\end{eqnarray*}
Let $v=P_{T-s}f$. Substituting $\partial_s P_{T-s}f=-L_{T-s}v$ and the expression for $\partial_s\Gamma(P_{T-s}f)$ above,
\begin{eqnarray}
& &\left(L_{T-s}+{\partial\over \partial s}\right)\Psi(s, P_{T-s}f, \Gamma(P_{T-s}f))\nonumber\\
&=&\partial_2\Psi L_{T-s}v+\partial_3 \Psi L\Gamma(v)+\partial_2^2\Psi \Gamma(v)+2\partial_2\partial_3\Psi\Gamma(v, \Gamma(v))\nonumber\\
& &\hskip0.5cm \ \ \ +\partial_3^2\Psi\Gamma(\Gamma(v))+\partial_1 \Psi-\partial_2\Psi L_{T-s}v\nonumber\\
& &\hskip0.5cm \ \ \ -2\partial_3\Psi \Gamma(v, Lv)+\partial_3\Psi\left.(\partial_t g)\right|_{T-s}(\nabla v, \nabla v)\nonumber\\
&=&\partial_1 \Psi+\partial_3\Psi\left[L_{T-s}\Gamma(v)-2\Gamma(v, L_{T-s}v)\right]+\partial_2^2\Psi \Gamma(v)\nonumber\\
& &\hskip2cm +2\partial_2\partial_3\Psi\Gamma(v, \Gamma(v))+\partial_3^2\Psi\Gamma(\Gamma(v))
+\partial_3\Psi\left.(\partial_t g)\right|_{T-s}(\nabla v, \nabla v)\nonumber\\
&=&\partial_1 \Psi+\partial_3\Psi\left[2|\nabla^2 v|^2+2\Ric(L)(\nabla v, \nabla v)\right]
+\partial_2^2\Psi \Gamma(v)\nonumber\\
& &\hskip2cm +2\partial_2\partial_3\Psi\Gamma(v, \Gamma(v))+\partial_3^2\Psi\Gamma(\Gamma(v))
+\partial_3\Psi\left.(\partial_t g)\right|_{T-s}(\nabla v, \nabla v)\nonumber\\
&=&\partial_1 \Psi+\partial_2^2\Psi \Gamma(v)+2\partial_2\partial_3\Psi\Gamma(v, \Gamma(v))+\partial_3^2\Psi\Gamma(\Gamma(v))\nonumber\\
& &\hskip2cm +2\partial_3\Psi\left[|\nabla^2 v|^2+\left(\tfrac12\left.(\partial_t g)\right|_{T-s}+\Ric(L)\right)(\nabla v, \nabla v)\right].\label{LsP}
\end{eqnarray}

\hfill $\square$

\begin{proposition} Assume the $K$-super Perelman condition. Initially let $f$ take values in a compact subinterval of $(0,1)$. Let $\mathcal{U}$ be smooth and positive on $(0,1)$, and let $C_{\alpha,K}\geq0$ be $C^1$ on $[0,T]$ such that
\begin{eqnarray}
{1\over 2}C_{\alpha, K}'(s)+KC_{\alpha, K}(s)\geq -\mathcal{U}\mathcal{U}''. \label{InequalityofC}
\end{eqnarray}
Let
\begin{eqnarray*}
F(s)=P_{T-s, T}\left(\sqrt{\mathcal{U}^2(P_{T-s}f)+C_{\alpha, K}(s) |\nabla P_{T-s} f|^2}\right).
\end{eqnarray*} 
Then
\begin{eqnarray*}
F'(s)\geq 0.
\end{eqnarray*}
\end{proposition}
{\it Proof}.  Let $\Psi(s, x, y)=\sqrt{\mathcal{U}^2(x)+C_{\alpha, K}(s)y}$.  Then we have (cf. \cite{BL1996})
\begin{eqnarray*}
\Psi\partial_1\Psi&=&{C'_{\alpha, K}\over 2}y, \ \ \ \ \ \Psi\partial_2\Psi=\mathcal{U}\mathcal{U}',\\
\Psi^3\partial^2_2\Psi&=&-\mathcal{U}^2\mathcal{U}'^2+\Psi^2(\mathcal{U}'^2+\mathcal{U}\mathcal{U}''),\\
\Psi\partial_3\Psi&=&{C_{\alpha, K}\over 2},\ \ \ \ \ \ \Psi^3\partial^2_3\Psi=-{C^2_{\alpha, K}\over 4},
\end{eqnarray*}
and 
\begin{eqnarray*}
\Psi^3\partial_2\partial_3\Psi=-{C_{\alpha, K}\over 2}\mathcal{U}\mathcal{U}'.
\end{eqnarray*}
Writing $C(s)=C_{\alpha, K}(s)$, and applying Proposition \ref{PhiK} to 
$$\Psi=\Psi(s, v, \Gamma(v))=\sqrt{\mathcal{U}^2(v)+C_{\alpha, K}(s)\Gamma(v)},$$we have 
\begin{eqnarray*}
\Psi^3 J&=&\Psi^2 {C'(s)\over2}\Gamma(v)+\Psi^2 C(s)\Gamma_{2,T-s}(v)\\
& &+\tfrac12\Psi^2C(s)(\partial_tg)|_{T-s}(\nabla v,\nabla v)-\mathcal U^2(v)\mathcal U'^2(v)\Gamma(v)\\
& &+\Psi^2(\mathcal U'^2(v)+\mathcal U(v)\mathcal U''(v))\Gamma(v)\\
& &-C(s)\mathcal U(v)\mathcal U'(v)\Gamma(v,\Gamma(v))-{C^2(s)\over4}\Gamma(\Gamma(v))\\
&=&\tfrac12[\mathcal U^2(v)+C(s)\Gamma(v)]C'(s)\Gamma(v)\\
& &+[\mathcal U^2(v)+C(s)\Gamma(v)]C(s)\Gamma_{2,T-s}(v)\\
& &+\tfrac12[\mathcal U^2(v)+C(s)\Gamma(v)]C(s)(\partial_tg)|_{T-s}(\nabla v,\nabla v)\\
& &-\mathcal U^2(v)\mathcal U'^2(v)\Gamma(v)\\
& &+[\mathcal U^2(v)+C(s)\Gamma(v)](\mathcal U'^2(v)+\mathcal U(v)\mathcal U''(v))\Gamma(v)\\
& &-C(s)\mathcal U(v)\mathcal U'(v)\Gamma(v,\Gamma(v))-{C^2(s)\over4}\Gamma(\Gamma(v)).
\end{eqnarray*}
This yields
\begin{eqnarray*}
\Psi^3J&=&C(s)\Gamma(v)\Bigl[C(s)\Gamma_{2,T-s}(v)
+\tfrac12 C(s)(\partial_tg)|_{T-s}(\nabla v,\nabla v)\\
& &\qquad+\left({C'(s)\over2}+\mathcal U(v)\mathcal U''(v)\right)\Gamma(v)\Bigr]
-{C^2(s)\over4}\Gamma(\Gamma(v))\\
& &+\mathcal U^2(v)\Bigl[C(s)\Gamma_{2,T-s}(v)
+\tfrac12 C(s)(\partial_tg)|_{T-s}(\nabla v,\nabla v)\\
& &\qquad+\left({C'(s)\over2}+\mathcal U(v)\mathcal U''(v)\right)\Gamma(v)\Bigr]\\
& &-C(s)\mathcal U(v)\mathcal U'(v)\Gamma(v,\Gamma(v))+C(s)\mathcal U'^2(v)\Gamma(v)^2.
\end{eqnarray*}
Note that for $\mathcal{U}=\Phi^{'}\circ \Phi^{-1}$, it holds  $\mathcal{U}(P_{T-s}f)\mathcal{U}''(P_{T-s}f)=-1$. For the coefficient in Theorem \ref{Th-GL}, we have
\begin{eqnarray*}
{C'(s)\over 2}+\mathcal{U}(P_{T-s}f)\mathcal{U}''(P_{T-s}f)=-KC(s),
\end{eqnarray*}
For a general coefficient satisfying the proposition, the same calculation has the additional nonnegative term
\[
[\mathcal U^2(v)+C(s)\Gamma(v)]\left[\tfrac12C'(s)+KC(s)+\mathcal U(v)\mathcal U''(v)\right]\Gamma(v).
\]
For the coefficient of Theorem \ref{Th-GL} this term vanishes, which yields
\begin{eqnarray}
\Psi^3J&=&C^2(s)\Bigl[\Gamma(v)\bigl(\Gamma_{2,T-s}(v)
+\tfrac12(\partial_tg)|_{T-s}(\nabla v,\nabla v)-K\Gamma(v)\bigr)\nonumber\\
& &\qquad-\tfrac14\Gamma(\Gamma(v))\Bigr]\nonumber\\
& &+C(s)\Bigl[\mathcal U^2(v)\bigl(\Gamma_{2,T-s}(v)
+\tfrac12(\partial_tg)|_{T-s}(\nabla v,\nabla v)-K\Gamma(v)\bigr)\nonumber\\
& &\qquad-\mathcal U(v)\mathcal U'(v)\Gamma(v,\Gamma(v))+\mathcal U'^2(v)\Gamma(v)^2\Bigr]\nonumber\\
&:=&Q_1+Q_2.\label{QQ}
\end{eqnarray}

\medskip

We use the following smooth dynamic form of the algebraic Kato
estimate. Its self-improvement role in $\Gamma$-calculus is classical;
see \cite{BGL2014}. Refined dynamic Bochner inequalities and improved
gradient estimates on time-dependent metric measure spaces were
established also by Kopfer \cite{Kopfer2019}. Here the required estimate
follows directly from the Hessian identity and the tensor bound. 
 
\begin{lemma}\label{Kato} The condition 
\begin{eqnarray}
{1\over 2}{\partial g\over \partial t}+Ric(L)\geq Kg,   \label{KSRF*}
\end{eqnarray} 
is equivalent to
\begin{eqnarray}
\Gamma_{2,t}(v)+\tfrac12\partial_tg(\nabla v,\nabla v)\geq K\Gamma_t(v), \ \ \label{KSRF}
\end{eqnarray} under which the time-dependent version of the Kato inequality holds
\begin{eqnarray}
4|\nabla v|^2 \left[|\nabla^2 v|^2_{\rm HS}+\left({1\over 2}{\partial g\over \partial t}+Ric(L)-Kg\right)(\nabla v, \nabla v)\right]\geq |\nabla |\nabla v|^2|^2,
 \label{Katoinequality1}
\end{eqnarray}
equivalently, 
\begin{eqnarray}
\Gamma(v)(\left[\Gamma_{2, T-s}(v)+\tfrac12(\partial_tg)|_{T-s}(\nabla v,\nabla v)\right]-K\Gamma(v))\geq {1\over 4}\Gamma(\Gamma(v)).  \label{Katoinequality2}
\end{eqnarray}
\end{lemma}
\begin{proof} Note that, for any vector field $\xi$ on $M$,  we have
\begin{eqnarray*}
 \nabla_\xi |\nabla v|^2=2\nabla^2 v (\nabla v, \xi).
\end{eqnarray*}
Hence
\begin{eqnarray*}
|\nabla |\nabla v|^2| &=&\sup\limits_{|\xi|=1} \nabla_{\xi} |\nabla v|^2\\
&=& 2\sup\limits_{|\xi|=1}\nabla^2 v (\nabla v, \xi)\\
&\leq& 2|\nabla^2 v|_{\rm HS}|\nabla v|.
\end{eqnarray*}
This proves the Kato inequality 
\begin{eqnarray}
|\nabla |\nabla v|^2|^2\leq 4|\nabla v|^2 |\nabla^2 v|^2_{\rm HS}, 
 \label{Katoinequality3}
\end{eqnarray}
which derives the desired inequality $(\ref{Katoinequality1})$ under the condition $(\ref{KSRF*})$. 

\end{proof}

\bigskip\noindent{\bf Remark.}
The equivalence between $(\ref{KSRF*})$ and $(\ref{KSRF})$ is standard in Bakry--Emery theory. It follows from the Bochner formula
$\Gamma_{2,t}(v)=|\nabla^2 v|^2_{\mathrm{HS}}+Ric(L)(\nabla v,\nabla v)$ and the fact that both sides of the inequality are pointwise and depend only on $\nabla^2 v$ and $\nabla v$; the tensor inequality follows by testing functions with prescribed gradient and zero Hessian at a point. The term $\tfrac12\partial_tg(\nabla v,\nabla v)$ is added separately in \eqref{KSRF}. The Kato inequality $(\ref{Katoinequality3})$ is purely algebraic and holds for any smooth $v$; combining it with $(\ref{KSRF*})$ yields $(\ref{Katoinequality1})$, and rewriting in terms of $\Gamma$ yields $(\ref{Katoinequality2})$.
\hfill $\square$

\subsection{Proof of the L\'evy-Gromov isoperimetric inequality} 

Let $Q=Q_1+Q_2$ denote the right-hand side of \eqref{QQ},  i.e., $\Psi^3 J=Q_1+Q_2$. We now prove that 
\(Q\ge 0.\)

First, applying the time-dependent Kato inequality in Lemma~\ref{Kato}  with $v=P_{T-s}f$, we have
\[
\Gamma(v)(\left[\Gamma_{2,T-s}(v)+\tfrac12(\partial_tg)|_{T-s}(\nabla v,\nabla v)\right]-K\Gamma(v))\ge\tfrac14\Gamma(\Gamma(v)),
\]
which yields 
$$Q_1:=C^2(s)\left[\Gamma(v)(\left[\Gamma_{2, T-s}(v)+\tfrac12(\partial_tg)|_{T-s}(\nabla v,\nabla v)\right]-K\Gamma(v))-{1\over 4}\Gamma(\Gamma(v))\right]\geq 0.$$
Thus
\begin{eqnarray}
\Psi^3J&\geq&Q_2\nonumber\\
&=:&C(s)\Bigl[\mathcal U^2(v)\bigl(\Gamma_{2,T-s}(v)
+\tfrac12(\partial_tg)|_{T-s}(\nabla v,\nabla v)-K\Gamma(v)\bigr)\nonumber\\
& &\qquad-\mathcal U(v)\mathcal U'(v)\Gamma(v,\Gamma(v))+\mathcal U'^2(v)\Gamma(v)^2\Bigr].\label{CS0}
\end{eqnarray}

Next, regard the second bracket as a quadratic form in $(\mathcal{U}(v),\mathcal{U}'(v))$:
\[
Q_2=C(s)\bigl[a\,\mathcal{U}(v)^2 -2b\,\mathcal{U}(v)\mathcal{U}'(v)+c\,\mathcal{U}'(v)^2\bigr]
\]
with $a=\left[\Gamma_{2,T-s}(v)+\tfrac12(\partial_tg)|_{T-s}(\nabla v,\nabla v)\right]-K\Gamma(v)$, $b=\tfrac12\Gamma(v,\Gamma(v))$, $c=\Gamma(v)^2$. Its discriminant is
\[
b^2-ac=\tfrac14\Gamma(v,\Gamma(v))^2-\bigl(\left[\Gamma_{2,T-s}(v)+\tfrac12(\partial_tg)|_{T-s}(\nabla v,\nabla v)\right]-K\Gamma(v)\bigr)\Gamma(v)^2.
\]
By Kato's inequality again and the Cauchy--Schwarz inequality,
\[
\Gamma(v,\Gamma(v))^2\le\Gamma(v)\Gamma(\Gamma(v))
\le 4\Gamma(v)^2\bigl(\left[\Gamma_{2,T-s}(v)+\tfrac12(\partial_tg)|_{T-s}(\nabla v,\nabla v)\right]-K\Gamma(v)\bigr),
\]
hence $b^2-ac\leq0$. Since $a\geq0$ by the dynamic curvature bound and $c\geq0$, the quadratic form is positive semidefinite, including its degenerate cases. Therefore $Q_2\geq0$. Hence
\(\Psi^3 J\geq 0\),
and, initially for $\varepsilon\leq f\leq1-\varepsilon$,
$\Psi\geq\min_{[\varepsilon,1-\varepsilon]}\mathcal U>0$.
For general smooth $0\leq f\leq1$, replace $f$ by
$(1-\varepsilon)f+\varepsilon/2$, prove the integrated comparison,
and pass to the limit by dominated convergence. For interior-valued
data, we have
\(J\geq 0\). Thus
\begin{eqnarray*} 
F'(s)=P_{T-s, T}J\geq 0, \ \ \forall\ s\in [0, T].
\end{eqnarray*}
Since $G(s,T)=F(T-s)$, this proves \eqref{ISO-3}. Repeating the argument with initial time $r$ proves the restarted version as well. \hfill $\square$

\subsection{Proof of the  converse statement}

\begin{proposition}
For a fixed $\alpha>0$, assume \eqref{ISO-restarted} for every smooth
$0\leq f\leq1$ with bounded derivatives and all initial times.
Then $\tfrac12\partial_tg+\Ric(L)\geq Kg$.
\end{proposition}

\begin{proof}
The proof adapts the stationary fixed-$\alpha$ converse of
\cite[p.~271]{BL1996}, including its perturbation $a+\varepsilon g$.
Short-time extraction of evolving curvature from semigroup inequalities
also appears in \cite{KopferSturm2021, LiLi2014arxiv, LL20}.
The initial-time restart below permits arbitrary local test functions;
the perturbative method itself is not new. 

Fix $s<T$ and apply \eqref{ISO-restarted} with initial time $r=s$, initially for $f$ taking values in a compact subinterval of $(0,1)$. Set
\[
u=f,\qquad q=|\nabla_{g(s)}u|^2,\qquad
A_t(z)=\sqrt{\mathcal U(z)^2+\alpha|\nabla_{g(t)}z|^2},
\]
and define
\[
h(s,t)=P_{s,t}\!\left(\sqrt{\mathcal U(u)^2+C_{\alpha,K}(t-s)q}\right)-A_t(P_{s,t}f).
\]
By \eqref{ISO-restarted}, \(h(s,t)\geq0\) for \(t\geq s\), while \(h(s,s)=0\) because \(C_{\alpha,K}(0)=\alpha\). Hence \(\partial_t h(s,t)|_{t=s}\geq0\).

By direct calculation, and making use of Lemma~\ref{lem:energy-derivative}, the derivative of the gap \(h(s,t)\) with respect to \(t\) at \(t=s\) is given by
\begin{align}
\left. \frac{\partial h(s,t)}{\partial t} \right|_{t=s}
&= L_s A_s(u) - dA_s(u)[L_s u] + \frac{C_{\alpha,K}'(0)}{2A_s(u)} q + \frac{\alpha}{2A_s(u)} S_s(u) \label{eq:gap-derivative}
\end{align}
where \(C_{\alpha,K}'(0)=2(1-K\alpha)\) and \(S_s(u) = (\partial_t g(s))(\nabla_{g(s)}u,\nabla_{g(s)}u)\). 
Multiplying \eqref{eq:gap-derivative} by \(A_s(u)^3\) and applying the Bochner formula, we obtain
\begin{align}
A_s(u)^3 \left. \frac{\partial  h}{\partial t} \right|_{t=s}
&= \alpha^2 \left( q \left( \Gamma_2(u) + \tfrac{1}{2} (\partial_t g)(\nabla u, \nabla u) - K q \right) - \tfrac{1}{4} \Gamma(q) \right) \nonumber \\
&\quad + \alpha \left( \mathcal{U}^2(u) \left( \Gamma_2(u) + \tfrac{1}{2} (\partial_t g)(\nabla u, \nabla u) - K q \right) \right. \nonumber \\
&\qquad \qquad \left. - \mathcal{U}(u)\mathcal{U}'(u) \Gamma(u, q) + \mathcal{U}'^2(u) q^2 \right) \nonumber \\
&\geq 0, \label{eq:gap-deriv-expanded}
\end{align}
where \(\Gamma_2(u) = \Gamma_{2, s}(u)\) and \(q = \Gamma(u) = |\nabla_{g(s)}u|^2_{g(s)}\).

It remains to extract the tensor inequality from \eqref{eq:gap-deriv-expanded}. Let \(a \in (0,1)\) be a constant and \(g \in C_b^\infty(M)\). Consider the perturbed initial data
\[
f_\varepsilon = a + \varepsilon g,
\]
which belongs to \([0,1]\) for all sufficiently small \(\varepsilon > 0\). At the restarted initial time, $u_\varepsilon=f_\varepsilon=a+\varepsilon v$, with $v=g$. Here $g$ is any bounded smooth test function with bounded derivatives. 

For the perturbation \(u_\varepsilon\), the gradient and its norm scale as
\[
\nabla u_\varepsilon = \varepsilon \nabla v, \qquad q_\varepsilon = \varepsilon^2 |\nabla v|^2.
\]
Moreover, the Bochner identity gives \(\Gamma_2(u_\varepsilon) = \varepsilon^2 \Gamma_2(v)\) at every point. Also \(S_s(u_\varepsilon)=\varepsilon^2S_s(v)\), \(\Gamma(q_\varepsilon)=\varepsilon^4\Gamma(|\nabla v|^2)\) and \(\Gamma(u_\varepsilon,q_\varepsilon)=\varepsilon^3\Gamma(v,|\nabla v|^2)\).

Substituting \(u_\varepsilon\) into \eqref{eq:gap-deriv-expanded}, we observe the following scalings:
\begin{itemize}
    \item The \(\alpha^2\) bracket is \(O(\varepsilon^4)\), since each of \(q_\varepsilon\Gamma_2(u_\varepsilon)\), \(q_\varepsilon S_s(u_\varepsilon)\), \(q_\varepsilon^2\) and \(\Gamma(q_\varepsilon)\) is \(O(\varepsilon^4)\).
    \item In the \(\alpha\) bracket, the term \(\mathcal{U}(u_\varepsilon)^2 \Gamma_2(u_\varepsilon) = \mathcal{U}(a)^2 \varepsilon^2 \Gamma_2(v) + O(\varepsilon^3)\).
    \item The terms \(- \mathcal{U}\mathcal{U}' \Gamma(u, q)\) and \(\mathcal{U}'^2 q^2\) are of order \(O(\varepsilon^3)\) and \(O(\varepsilon^4)\), respectively.
\end{itemize}
Dividing \eqref{eq:gap-deriv-expanded} by \(\alpha \varepsilon^2 > 0\), and taking the limit as \(\varepsilon \to 0\), all terms of order higher than \(\varepsilon^2\) in the unscaled numerator vanish after division, leaving
\[
\mathcal{U}(a)^2 \left( \Gamma_2(v) + \tfrac{1}{2} (\partial_t g)(\nabla v, \nabla v) - K |\nabla v|^2 \right) \geq 0.
\]
Since $\mathcal U(a)>0$ and $v=g$ is an arbitrary admissible test function at time $s$, we obtain the pointwise inequality
\[
\Gamma_2(v) + \tfrac{1}{2} \partial_t g(\nabla v, \nabla v) - K |\nabla v|^2 \geq 0.
\]

At a chosen point \(x_0\), use normal coordinates for \(g(s)\) and a cutoff equal to one nearby to choose \(v\) with an arbitrary prescribed gradient \(V \in T_{x_0}M\) and zero Hessian, \(\nabla^2 v(x_0) = 0\). For such a function, the Bochner identity yields \(\Gamma_2(v)(x_0) = \Ric(L)(\nabla v, \nabla v)(x_0)\). The pointwise inequality becomes
\[
\left( \Ric(L) + \tfrac{1}{2}\partial_t g - K g \right)(V, V) \geq 0.
\]
Because \(V\) is arbitrary, this establishes the \(K\)-super Perelman Ricci flow inequality:
\[
\frac{1}{2}\partial_t g + \Ric_{g(s)} + \nabla^2_{g(s)}\phi(s) \geq K g(s).
\]
This proves the tensor inequality for every $s<T$; continuity gives it at $T$. The fixed-origin inequalities alone only yield the corresponding condition on their heat range unless an additional local two-jet approximation argument is supplied.
\end{proof}

\subsection{Equality in the interpolation}

From the proof of $J\geq0$ we obtain the following equality criterion for the coefficient $C_{\alpha,K}$ of Theorem~\ref{Th-GL}.

\begin{theorem}\label{KPRF1} Under the condition
\begin{eqnarray}
{1\over 2}{\partial g\over \partial t}+Ric(L)\geq Kg,\label{KSRF1}
\end{eqnarray}
at an interpolation time with $C(s)>0$ and $\Psi>0$, $J=0$ if and only if $Q_1=Q_2=0$, where the metric derivative is included as in \eqref{QQ}. For $0<s<T$, if the heat kernel is strictly positive and the displayed terms are defined, $F'(s)=0$ at a point if and only if $J$ vanishes identically in space at that interpolation time. At $C(s)=0$, equality is read directly from \eqref{LsP}.
These equalities are conditions on the chosen function and do not imply the tensor equality
\begin{eqnarray}
{1\over 2}{\partial g\over \partial t}+Ric(L)=Kg.\label{KRF1}
\end{eqnarray}
If \eqref{KRF1} is imposed separately, preservation of $e^{-\phi(t)}dv_{g(t)}$ is equivalent to
\begin{eqnarray}
{\partial\phi\over\partial t}=-\Delta\phi-R+nK.\label{KRF3}
\end{eqnarray}
\end{theorem}
\begin{proof}
Both $Q_1$ and $Q_2$ are nonnegative and $\Psi^3J=Q_1+Q_2$, proving the pointwise criterion. Positivity of the heat kernel gives the statement about $F'(s)=P_{T-s,T}J$. If $f$ is constant, $J=F'(s)=0$ for every super flow, so tensor equality cannot follow. Conversely, even tensor equality does not remove the Hessian defects for an arbitrary function. Finally,
\[
\partial_t(e^{-\phi}dv_g)=\left(-\partial_t\phi+\tfrac12\operatorname{tr}_g\partial_tg\right)e^{-\phi}dv_g,
\qquad \tfrac12\operatorname{tr}_g\partial_tg=-R-\Delta\phi+nK,
\]
which proves \eqref{KRF3}.
\end{proof}

In particular, when $K=0$, we have
\begin{theorem}\label{KPRF2}Under the condition
\begin{eqnarray}
{1\over2}{\partial g\over\partial t}+Ric(L)\geq0,\label{KSRFK=0}
\end{eqnarray}
the equality criterion of Theorem~\ref{KPRF1} remains valid, using $C_{\alpha,0}(s)=2s+\alpha$. If the tensor equality and preservation of the weighted measure are imposed, they are equivalent to the modified Ricci flow system of Perelman \cite{P1}:
\begin{eqnarray}
{\partial g\over\partial t}&=&-2(Ric+\nabla^2\phi),\label{KRF4}\\
{\partial\phi\over\partial t}&=&-\Delta\phi-R.\label{KRF5}
\end{eqnarray}
Equality for one test function alone does not imply this system.
\end{theorem}
\begin{proof}
Set $K=0$ in \eqref{KRF1} and \eqref{KRF3}. Conversely, the displayed system gives tensor equality and, by the preceding volume derivative, preservation of the weighted measure.
\end{proof}

\section{Concentration inequalities on super Perelman Ricci flows}\label{sec:concentration}

We now give an application of Theorem \ref{Th-GL} in measure concentration phenomena.

\begin{theorem} Let $(M, g(t), \phi(t), t\in [0, \infty))$ be a complete Riemannian manifold  with a family of time dependent metrics $g(t)$ and potentials $\phi(t)\in C^2(M)$. Suppose that the weighted volume measure $d\mu=e^{-\phi(t)}dv(g(t))$ does not change in $t$, where $dv(g(t))$ is the standard volume measure on $(M, g(t))$. Suppose that $(M, g(t), \phi(t), t\in [0, \infty))$ is a $K$-super Perelman Ricci flow, i.e., 
$${1\over 2}{\partial g\over \partial t}+Ric+\nabla^2\phi\geq Kg,$$ 
where $K>0$ is a constant. Assume in addition that $\mu(M)=1$ and that $P_tf\longrightarrow\mu(f)$ in $L^1(\mu)$ for every bounded smooth $f$. In this theorem $\mu_+$ and the initial gradients are computed using $g(0)$. Then for any Borel subset $A\subset M$, we have
\begin{eqnarray}
\mu_{+}(\partial A)\geq\sqrt{K}\mathcal{U}(\mu(A)). \label{LGI-1}
\end{eqnarray}
\end{theorem}
\begin{proof}
From the L\'evy-Gromov isoperimetric inequality  $(\ref{ISO-3})$ we have
\begin{eqnarray}
\sqrt{\mathcal{U}^2(P_tf)+\alpha |\nabla P_t f|^2}\leq P_{t}\left(
\sqrt{\mathcal{U}^2(f)+C_{\alpha, K}(t) |\nabla f|^2}\right). \label{ISO-4}
\end{eqnarray}
Take $\alpha=0$ in \eqref{ISO-4} and integrate against $\mu$. Since $\int_M L_tu\,d\mu=0$ and $\mu$ is fixed, differentiation in $t$ gives $\int_M P_tu\,d\mu=\int_Mu\,d\mu$. Thus
\begin{eqnarray*}
\int_M\mathcal{U}(P_tf)d\mu
&\leq&\int_M\sqrt{\mathcal{U}^2(f)+C_{0,K}(t)|\nabla f|^2_{g(0)}}d\mu.
\end{eqnarray*}
The assumed $L^1$ convergence and continuity and boundedness of $\mathcal{U}$ imply convergence of the left-hand side to $\mathcal{U}(\mu(f))$. Dominated convergence on the right gives
\begin{eqnarray}
\mathcal{U}^2(\mu(f))\leq
\left(\int_M\sqrt{\mathcal{U}^2(f)+K^{-1}|\nabla f|^2_{g(0)}}d\mu\right)^2.\label{UA}
\end{eqnarray}
For a smooth set $A$, choose $0\leq f_n\leq1$ converging to $1_A$ in $L^1(\mu)$ with $\int|\nabla f_n|_{g(0)}d\mu$ tending to its weighted perimeter $\mu_{+}(\partial A)$. The inequality $\sqrt{a^2+b^2}\leq a+b$ for $a,b\geq0$ and dominated convergence give
\begin{eqnarray*}
\sqrt K\mathcal{U}(\mu(A))\leq\mu_+(\partial A).
\end{eqnarray*}
For arbitrary Borel sets use the distance cutoffs along a sequence realizing the lower Minkowski content, with smooth approximation in $g(0)$. If that content is infinite the conclusion is immediate. No expression such as $|\nabla1_A|$ is being treated as an ordinary function.
\end{proof}

\begin{remark}[Which concentration statement is obtained]
The passage from a Gaussian isoperimetric profile to enlargement and
concentration is classical \cite{BL1996,BGL2014}. The theorem above
uses a common invariant probability measure and mixing to transfer the
finite-time interpolation to the initial weighted geometry.
This should be distinguished from the conjugate heat-kernel setting:
Hein--Naber \cite{HeinNaber2014} prove sharp logarithmic Sobolev and
Gaussian concentration inequalities for those time-dependent probability
measures, and \cite{Koirala2026} gives their sharp Gaussian profile.
The latter is already contained in the overlapping finite-time case
described in Remark~\ref{rem:literature-overlap}; it is not a consequence
of the fixed-measure mixing hypothesis of the theorem above.
\end{remark}

\begin{remark}
\noindent The additional convergence assumption is essential. On $\mathbb R$, take $K=1$, $g(t)=e^{2t}dx^2$ and $\phi(t,x)=x^2/4+t+\frac12\log(4\pi)$. Then $\mu$ is the centered Gaussian of variance $2$ and
\[
\tfrac12\partial_tg+Ric(L_t)=g(t)+\tfrac12dx^2\geq g(t).
\]
Nevertheless the boundary measure of a half-line of mass $1/2$, in $g(0)$, is $1/\sqrt{4\pi}<\mathcal U(1/2)$. Thus the super flow condition and fixed probability measure alone cannot imply \eqref{LGI-1}. Here $L_t=e^{-2t}(\partial_x^2-\frac{x}{2}\partial_x)$, so only a finite total diffusion time elapses as $t\to\infty$.

The same obstruction occurs with bounded drift: on the round
three-sphere of radius $2$, let $g(t)=e^{2t}g_0$ and
$\phi(t)=3t+\log\Vol_{g_0}(S^3)$. Then
$\Ric_{g_0}=\tfrac12g_0$ and the $K=1$ super condition holds,
but a hemisphere has initial normalized perimeter
$1/\pi<\mathcal U(1/2)$. Here again only a finite total diffusion
time elapses.

If $\mu(A)\geq\Phi(a)$, the isoperimetric inequality \eqref{LGI-1} gives, in the initial metric,
\[
\mu(A_r)\geq\Phi(a+\sqrt K r).
\]
Indeed the lower right derivative of $f(r)=\mu(A_r)$ is at least $\sqrt K\mathcal U(f(r))$. The derivative of $\Phi^{-1}(f(r))$ is therefore at least $\sqrt K$ wherever $0<f<1$; integration proves the assertion, with approximation at exceptional radii. The finite-dimensional super condition implies the infinite-dimensional one by adding the nonnegative gradient tensor, so the same result holds under the same explicit mixing assumption. It is not a conclusion about monotonicity of frozen isoperimetric profiles.
\end{remark}

\section{One-dimensional models and the limits of comparison}
\label{sec:one-dim}
The following stationary examples distinguish sharp comparison models
from reflected interval problems. The comparison and rigidity results recalled here are classical;
their hypotheses are separate from those of the dynamic interpolation.
For static nonsmooth spaces, Ambrosio--Mondino
\cite{AmbrosioMondino2016} proved the local Bobkov and positive-curvature
Gaussian comparisons in the $RCD(K,\infty)$ setting.
Finite-dimensional model comparisons \cite{Milman2015} and
finite-dimensional metric-measure rigidity \cite{CavallettiMondino2017}
are different from the Gaussian factor statement below.

\subsection{Gaussian and reflected models}\label{sec:1D-model}
\begin{proposition}[Stationary models]
For $K\in\mathbb R$, let $V_K(x)=Kx^2/2$ and
\[
\rho_K(x)=Z_K^{-1}e^{-Kx^2/2},\qquad \mu_K=\rho_K\,dx,
\]
where $D_K=\mathbb R$, $Z_K=\sqrt{2\pi/K}$ for $K>0$, and
$D_K=[-r,r]$, $Z_K=\int_{-r}^r e^{-Kx^2/2}\,dx$ for $K\leq0$.
Then $L_K=d^2/dx^2-Kx\,d/dx$ has $\Ric(L_K)=K$.
On the compact intervals its Neumann realization is conservative,
symmetric in $L^2(\mu_K)$, and converges to the mean. Its finite-time
interpolation has coefficient $C_{\alpha,K}$, with
$C_{\alpha,0}(t)=2t+\alpha$.
\end{proposition}
\begin{proof}
The normalized potential is $V_K+\log Z_K$ and $V_K''=K$.
Since $\rho_K'=-Kx\rho_K$, integration by parts for Neumann $h$ gives
\[
\int fL_Kh\,d\mu_K=-\int f'h'\,d\mu_K.
\]
The compact Neumann operator has discrete spectrum, constants as its
kernel, and a positive first nonzero eigenvalue. This proves convergence
in $L^2$, hence in $L^1$ for bounded data. For a smooth Neumann heat
solution, $u_x=(|u_x|^2)_x=0$ at the endpoints. The local interpolation
calculation therefore applies with the Neumann comparison principle,
first for data bounded away from $0,1$ and then by approximation.
\end{proof}
\begin{remark}
At $K=0$, $\mu_K$ is normalized Lebesgue measure, with $Z_0=2r$.
At $K<0$ it is a log-convex density proportional to $e^{|K|x^2/2}$
on a finite interval. The full-line density is not integrable, and the
hyperbolic line, intrinsically a line with zero Ricci curvature and
infinite length measure, is not a substitute probability model.
The reflected models have boundary and are not covered verbatim by
the boundaryless hypotheses of Sections 2--4. Moreover
$C_{0,K}(t)\to\infty$ for $K\leq0$, so convergence to the mean does
not yield a positive Gaussian isoperimetric constant by this limit.
\end{remark}

\subsection{Gaussian comparison and rigidity}\label{sec:1D-concentration}
\begin{theorem}[Classical Gaussian comparison and splitting]
\label{Th-concentration-1D}\label{thm:correct}
Let $K>0$ and, on $\mathbb R$, put
\[
\Phi_K(x)=\Phi(\sqrt Kx),\qquad
\mathcal U_K=\sqrt K\mathcal U,\qquad\gamma_K=\mu_K.
\]
Then
\begin{equation}\label{eq:LG-UK}
\Per_{\mu_K}(A)\geq\mathcal U_K(\mu_K(A)).
\end{equation}
Half-lines attain equality. For Borel $A$ with
$\mu_K(A)\geq\Phi_K(a)$,
\begin{equation}\label{eq:1D-concentration}
\mu_K(A_r)\geq\Phi_K(a+r),\qquad r\geq0.
\end{equation}
More generally, on a connected complete smooth weighted probability
manifold without boundary satisfying
\begin{equation}\label{eq:spatial}
\Ric_g+\Hess_g\phi\geq Kg,
\end{equation}
equality in $\Per_\mu(A)\geq\sqrt K\mathcal U(\mu(A))$ at a
nontrivial mass implies the weighted isometric splitting
\begin{equation}\label{eq:splitting}
(M,g,\mu)\simeq(\mathbb R,dx^2,\gamma_K)\times(M',g',\mu'),
\end{equation}
where $\mu'(M')=1$ and $\Ric(L')\geq Kg'$. In a suitable splitting,
$A=(-\infty,b]\times M'$ up to a null set. Only when $n=1$ does
this identify the whole space with a Gaussian line.
\end{theorem}
\begin{proof}
The comparison is due to Bakry--Ledoux \cite{BL1996}; the splitting is the known rigidity result attributed to Morgan
\cite{Morgan2005} in \cite{Bouvrie2017}; the precise product statement
and a semigroup proof are given in Theorems 1.4 and 6.5 of the latter. Restriction of
\eqref{eq:spatial} to the transverse factor gives its curvature bound.
Product halfspaces have mass $\Phi_K(b)$ and perimeter $\rho_K(b)$,
which proves sharpness and explains why a probability transverse factor
cannot be excluded. Integrating the perimeter comparison along
neighborhoods gives $\frac{d}{dr}\Phi_K^{-1}(\mu_K(A_r))\geq1$
where the mass is between zero and one, and proves
\eqref{eq:1D-concentration} by approximation at exceptional radii.
For arbitrary Borel representatives, outer Minkowski content is at
least BV perimeter; the two notions need not always coincide.
\end{proof}

\begin{proposition}[An elementary half-line equality argument]
\label{prop:onedim}
Let $\rho=e^{-\phi}$ be a smooth positive probability density on
$\mathbb R$ with $\phi''\geq K>0$. If a half-line attains the Gaussian
comparison at one nontrivial mass, then
$\phi(x)=K(x-b)^2/2+\log Z_K$ for some $b\in\mathbb R$.
\end{proposition}
\begin{proof}
Set $F(x)=\int_{-\infty}^x\rho$ and $J=\rho\circ F^{-1}$.
Then $J'=-\phi'(F^{-1})$ and $J''=-\phi''(F^{-1})/J$.
For $J_K=\sqrt K\mathcal U$ one has $J_K''=-K/J_K$ and
$J\geq J_K$ by Gaussian comparison. Thus $D=J-J_K$ satisfies
\[
D\geq0,\qquad D''\leq\frac{K}{JJ_K}D.
\]
Equality at an interior mass and the strong maximum principle applied
to $-D$ on compact subintervals of $(0,1)$ give $D\equiv0$.
Hence $\phi''=K$; integration and normalization finish the proof.
\end{proof}

\subsection{Nonpositive curvature and reflected concentration}
\begin{proposition}\label{prop:zero}
On a connected smooth weighted probability manifold with positive
density, zero BV perimeter forces the mass to be zero or one.
For the reflected quadratic models with $K\leq0$,
\begin{equation}\label{eq:1D-compact-perimeter}
P_{\mu_K}(A)\geq1/Z_K,\qquad0<\mu_K(A)<1,
\end{equation}
and, with neighborhoods relative to $D_K$,
\begin{equation}\label{eq:1D-compact-enlargement}
\mu_K(A_a)\geq\min\{1,\mu_K(A)+a/Z_K\},\qquad a\geq0.
\end{equation}
The latter estimate is sharp for uniform boundary intervals when $K=0$;
no sharpness for $K<0$ is asserted.
\end{proposition}
\begin{proof}
Zero weighted perimeter makes the distributional derivative of $1_A$
zero locally, because the density has positive upper and lower bounds
on compact coordinate neighborhoods. Connectedness then makes $1_A$
constant almost everywhere. On $D_K$, every nontrivial set of finite
relative perimeter has an interior jump, costing at least
$\min\rho_K=1/Z_K$. At positive radii bounded away from zero only
finitely many complementary gaps of a closed set remain. The
enlargement mass is locally absolutely continuous, with derivative at
least $1/Z_K$ until it reaches one. Integration proves
\eqref{eq:1D-compact-enlargement}. Closing a Borel set leaves its
positive-radius neighborhoods unchanged and can only increase its
initial mass. At $K=0$ a boundary interval has perimeter $1/(2r)$
and grows at exactly this rate until it fills $D_K$.
\end{proof}

\subsection{The fixed-interval variational problem}\label{sec:1D-variation}
\begin{proposition}\label{prop:1D-variation}
Let $D=[-r,r]$, $\phi\in C^2(D)$, $\rho=e^{-\phi}/Z$, and
$\mu=\rho\,dx$, with $Z$ chosen to make $\mu(D)=1$. Define
\[
P_\mu(A)=\sum_{x\in\partial^*A\cap(-r,r)}\rho(x),\qquad
h(\beta)=\inf_{\mu(A)=\beta}P_\mu(A).
\]
For $0<\beta<1$ a minimizer exists and is a finite union of intervals
up to null sets. Its interior left and right endpoints satisfy,
for one multiplier $\lambda$,
\begin{equation}\label{eq:1D-stationarity}
\phi'(a)=-\lambda,\qquad \phi'(b)=\lambda.
\end{equation}
An interval component with two interior endpoints also satisfies
\begin{equation}\label{eq:1D-stability}
\frac{\phi''(a)}{\rho(a)}+\frac{\phi''(b)}{\rho(b)}\leq0.
\end{equation}
If $\phi''\geq0$, a boundary interval is a minimizer and
\begin{equation}\label{eq:1D-logconcave}
h(\beta)=\min\{\rho(b),\rho(a)\},\quad
\int_{-r}^b\rho=\beta,\quad\int_a^r\rho=\beta.
\end{equation}
Without this additional convexity, connectedness and uniqueness are
not implied by $\phi''\geq K$.
\end{proposition}
\begin{proof}
The positive minimum of $\rho$ controls ordinary BV perimeter.
BV compactness, continuity of mass and lower semicontinuity give a
minimizer; finite perimeter permits only finitely many unit jumps.
Varying $P_\mu+\lambda(\mu-\beta)$ gives
$\rho'(a)-\lambda\rho(a)=0$ and $\rho'(b)+\lambda\rho(b)=0$,
hence \eqref{eq:1D-stationarity}. A mass-preserving variation with
$a'=1/\rho(a)$, $b'=1/\rho(b)$ has second perimeter derivative
$-\phi''(a)/\rho(a)-\phi''(b)/\rho(b)$, proving
\eqref{eq:1D-stability}.
For \eqref{eq:1D-logconcave}, use mass coordinates
$F(x)=\int_{-r}^x\rho$ and $J=\rho\circ F^{-1}$, where
$J''=-\phi''(F^{-1})/J\leq0$. Move two interior endpoints with
total mass fixed. The sum of their costs is concave in the variation
parameter, so it cannot increase when moved to a suitable extreme
position. At that position endpoints meet or reach the boundary;
removing coincident endpoints can only decrease perimeter. Iteration
leaves a single interior endpoint, proving the formula. This is the
classical one-dimensional log-concave reduction; see
\cite{Milman2015,RosalesCaneteBayleMorgan2008}.
\end{proof}

\begin{remark}[Limits of the stationary conditions]\label{ex:1D-disconnected}
For an even $\phi$ and $[-c,c]$, stationarity gives
$\lambda=\phi'(c)$, not $\phi'(c)=0$. A boundary interval is fixed
by its mass; its multiplier does not prove minimality. For a concrete
failure of connectedness, take $\phi=-10x^2$ on $[-1,1]$ and
$A_\varepsilon=[-1,-\varepsilon]\cup[\varepsilon,1]$.
Its mass tends to one and its perimeter tends to $2/Z$.
Any single interval of mass tending to one has endpoints tending to
$-1,1$ and perimeter with lower limit at least $e^{10}/Z>2/Z$.
Thus, for sufficiently small $\varepsilon$, no single interval of
that mass is a minimizer. Moreover $\phi''\geq K<0$ does not imply
monotonicity of $\phi'$, and $\phi''\geq0$ does not imply strict
monotonicity or uniqueness. For example, the uniform density has two
reflected boundary minimizers at every nontrivial mass.
\end{remark}

\subsection{Limits of a prescribed interval comparison}
\begin{remark}
For $K\leq0$, a quadratic interval with normalization $Z_K$ has
$h_K(1/2)\geq1/Z_K$. A normalized circle of length $\ell$ has
$\Ric=0\geq K$ and half-circle perimeter $2/\ell$. Taking
$\ell=4Z_K$ disproves comparison with that fixed interval, and letting
$\ell\to\infty$ shows that no positive bound at mass $1/2$ depends
only on $K$. Flat tori give the same conclusion in every fixed
dimension at least two, also for finite $m$ in its admissible range.
For $K>0$, every finite centered Gaussian truncation instead satisfies
\[
h_K(1/2)=1/Z_K>\sqrt{K/(2\pi)},\qquad
Z_K=\int_{-r_K}^{r_K}e^{-Kx^2/2}\,dx<\sqrt{2\pi/K},
\]
by \eqref{eq:1D-logconcave}; the full Gaussian therefore disproves
its universality in the $CD(K,\infty)$ class.
For finite $m>1$, the equality equation is
$V''-(V')^2/(m-1)=K$. A quadratic potential with $K\ne0$ has
left-hand side $K-K^2x^2/(m-1)$, so does not satisfy the same finite
$CD(K,m)$ bound on a nontrivial interval. The positive-curvature
spherical model has density proportional to
$\cos^{m-1}(\sqrt{K/(m-1)}x)$ on its natural positivity interval,
with vanishing endpoint density. More general sharp comparisons with
diameter information involve a family of model densities
\cite{Milman2015}, not an arbitrary prescribed Neumann interval.
\end{remark}

\subsection{Dynamic bounds and frozen-time geometry}
\label{sec:1D-dynamic-limits}
\begin{remark}\label{ex:1D-profile-time}
For $n<N<\infty$, set
$\Ric_{N,n}(L_t)=\Ric_{g(t)}+\nabla^2\phi-d\phi\otimes d\phi/(N-n)$;
omit the last term at $N=\infty$, and require spatially constant
$\phi$ at $N=n$. Suppose
\begin{equation}\label{eq:superRF}
\tfrac12\partial_tg+\Ric_{N,n}(L_t)\geq Kg,
\qquad \partial_t\phi=\tfrac12\operatorname{tr}_g\partial_tg.
\end{equation}
The measure is fixed, but the spatial bound is only
$\Ric_{N,n}(L_t)\geq Kg-\tfrac12\partial_tg$.
In particular frozen profiles need not be monotone. On the round
$S^3$ with $\Ric_{g_0}=2g_0$, the measure-preserving families
\[
g(t)=e^{\pm2t}g_0,\qquad
\phi(t)=\pm3t+\log\Vol_{g_0}(S^3)
\]
both satisfy \eqref{eq:superRF} with $K=1$, for all $N\geq3$,
and their profiles are $e^{\mp t}h_{M,\phi(0)}$.
An individual nonmonotone example is
\[
g(t)=e^{\frac15\sin t}g_0,\quad
\phi(t)=\tfrac3{10}\sin t+\log\Vol_{g_0}(S^3),\quad
h_{M,\phi(t)}=e^{-\frac1{10}\sin t}h_{M,\phi(0)}.
\]
Indeed the dynamic tensor is
$(\frac1{10}\cos t+2e^{-\frac15\sin t})g(t)>g(t)$.
For the expanding and contracting examples the neighborhoods of fixed
radius $a$ are respectively $A_{e^{-t}a}(0)$ and $A_{e^ta}(0)$,
so enlargement probabilities also have opposite time directions.
These facts do not contradict semigroup interpolation monotonicity.
\end{remark}

\begin{remark}[Equality at one time does not determine the flow]
For $K>0$ and $0\leq t\leq T$, let
\[
g(t)=e^{2K(t-T)}dx^2,\qquad
\phi(t,x)=Kx^2/2+K(t-T)+\log Z_K.
\]
Then $\mu=\gamma_K$ is fixed,
$\Ric(L_t)=Kdx^2\geq Kg(t)$, and $\tfrac12\partial_tg=Kg(t)$.
For $A=(-\infty,b]$,
\[
\Per_{\mu,g(t)}(A)=e^{K(T-t)}\rho_K(b)
=e^{K(T-t)}\sqrt K\mathcal U(\mu(A)).
\]
Equality with the fixed Gaussian bound holds at $t=T$ and is strict
for $t<T$. Thus even a flow satisfying the spatial comparison at
every time need not be stationary if equality is known at one time.
\end{remark}

\begin{flushleft}
\medskip\noindent

Xiang-Dong Li

Academy of Mathematics and System Science, Chinese
Academy of Sciences, 55, Zhongguancun East Road, Beijing, 100190, China \ E-mail: xdli@amt.ac.cn\\

and \\

School of Mathematical Sciences, University of Chinese Academy of Sciences, Beijing 100049, China\\

Email: xdli@amt.ac.cn
\end{flushleft}

\end{document}